\documentclass[11pt,a4paper]{article}
\usepackage[utf8]{inputenc}
\usepackage[T1]{fontenc}
\usepackage{amsmath,amssymb,amsthm}
\usepackage{mathrsfs}

\newtheorem{theorem}{Theorem}[section]
\newtheorem{lemma}[theorem]{Lemma}
\theoremstyle{remark}
\newtheorem{remark}[theorem]{Remark}

\numberwithin{equation}{section}

\newcommand{\R}{\mathbb{R}}
\newcommand{\N}{\mathbb{N}}
\newcommand{\Cclass}{\mathcal{C}}
\newcommand{\Hmeas}{\mathcal{H}}

\newcommand{\Hn}{\mathcal{H}^{n-1}}
\DeclareMathOperator{\diver}{div}

\title{On the exterior Dirichlet problem for variational integrals with linear growth: existence, uniqueness and regularity of solutions from the class $BV$}
\author{Michael Bildhauer \and Martin Fuchs}
\date{}

\begin{document}

\maketitle

\begin{abstract}
We discuss the variational problem of minimizing an energy functional with density $f(\nabla u)$ being of linear growth among functions $u: \Omega \to \R$ with prescribed Dirichlet boundary data $u_0$ on $\partial\Omega$, where $\Omega \subset \R^n$ is an exterior domain, e.g., the complement of a closed ball. We prove the existence of nonconstant BV-solutions, their uniqueness and regularity, provided $f$ satisfies the condition of $\mu$-ellipticity for a natural range of the exponent $\mu$ and  $u_0$ is not constant on $\partial\Omega.$ 
\end{abstract}



\section{Introduction}

We investigate the exterior Dirichlet problem
\begin{equation}
\left\{
\begin{array}{l@{\;}l}
\diver(\nabla f(\nabla u)) = 0 & \text{on } \Omega, \\[4pt]
u = u_0 & \text{on } \partial\Omega,
\end{array}
\right.
\end{equation}
for the simple choice
\begin{equation}
\Omega := \R^n - \overline{B}, \quad B := \{x \in \R^n : |x| < 1\},
\end{equation}
with a given function
\begin{equation}
u_0 \in C^1(\overline{B})
\end{equation}
and a density $f \in C^2(\R^n)$ satisfying
\begin{equation}
f(0) = 0, \quad \nabla f(0) = 0, \quad \nabla f \in L^\infty(\R^n, \R^n)
\end{equation}
together with the condition of $\mu$-ellipticity: for some exponent $\mu > 1$ it holds with constants $\lambda, \Lambda > 0$
\begin{equation}
\lambda (1 + |P|)^{-\mu} |Q|^2 \leq D^2 f(P)(Q,Q) \leq \Lambda \frac{|Q|^2}{1 + |P|}
\end{equation}
for any $P, Q \in \R^n$. Due to (1.4) and (1.5) the density $f$ is strictly convex and of linear growth.

The most prominent example is given by the area integrand $f_0(P) := \sqrt{1 + |P|^2}-1$, which satisfies (1.5) with the choice $\mu = 3$. In the case that $n = 2$, problem (1.1) describes the exterior Dirichlet problem for nonparametric minimal surfaces and as for instance Theorem 11.4 in Osserman's book [1] shows, the existence of solutions to (1.1) can in general not be guaranteed. For a further discussion of the exterior problem in the setting of minimal surfaces we refer to Kuwert [2], Kutev and Tomi [3], do Esp\'irito-Santo and Ripoll [4], Ripoll and Tomi [5], and to Aiolfi, Assmann and Ripoll [6], where the interested reader will find a complete picture and further references.

In our investigations we will not make a significant contribution to the minimal surface case, since for $n = 2$ we mostly work with the bound $\mu < 3$ in condition (1.5). However, we can deal with a rather general class of densities $f$. In a first step we replace (1.1) by the variational problem
\begin{equation}
\int_\Omega f(\nabla u)\,dx \to \min
\end{equation}
among functions $u: \overline{\Omega} \to \R$ such that $u = u_0$ on $\partial\Omega$.

Due to the linear growth of $f$ we have to reformulate (1.6) in an appropriate weak setting. We adopt the methods and use the notation introduced in the monographs of Giusti [7] and of Ambrosio, Fusco and Pallara [8] (compare also [9]) and consider the class
\begin{equation}
\begin{aligned}
\Cclass := \bigg\{ u : \Omega \to \R \text{ measurable} \;\bigg|\; &u \in BV(B_R - \overline{B}) \\
&\text{for any } R > 1 \text{ and } \int_\Omega f(\nabla u) < \infty \bigg\},
\end{aligned}
\end{equation}
where $f(\nabla u)$ is a convex function of the measure $\nabla u$. By definition it holds ($f_\infty :=$ recession function of $f$)
\[
\int_\Omega f(\nabla u) := \int_\Omega f(\nabla^a u)\,dx + \int_\Omega f_\infty\left(\frac{\nabla^s u}{|\nabla^s u|}\right) d|\nabla^s u|,
\]
 $\nabla^a u$ and $\nabla^s u$ denoting the regular and singular part of $\nabla u$. Clearly a trace on $\partial\Omega = \partial B$ is well-defined for functions $u$ from $\Cclass$.  
 
In a second step we pass from (1.6) to the minimization problem
\begin{equation}
\left\{
\begin{aligned}
J[u] &:= \int_\Omega f(\nabla u) + \int_{\partial\Omega} f_\infty((u_0 - u)\mathcal{N})\,d\Hmeas^{n-1} \\
&\to \min \text{ in } \Cclass.
\end{aligned}
\right.
\end{equation}
Here $\mathcal{N}$ is the exterior normal to $\partial\Omega,$ and in the expression $u_0 - u$ the quantity $u$ represents the aforementioned trace of $u$. Clearly, affine functions $\ell$ with $\nabla \ell \neq 0$ do not belong to the class $\Cclass$, and in order to exclude constant solutions of problem (1.8), we impose the following assumption on the function $u_0$ from (1.3):\begin{equation}
  \Hn\bigl(\{x\in\partial\Omega : u_0(x)=a\}\bigr) < \Hn(\partial\Omega)
  \quad\text{for any } a\in\mathbb{R},
  \end{equation}
i.e.\ $u_0$ is not $\Hn$-almost everywhere equal to a constant on $\partial\Omega$. Since $u_0$ is continuous on $\partial\Omega$ by (1.3), condition (1.9) simply means that $u_0$ is not constant on $\partial\Omega$.

Condition (1.9) is also necessary for the non-constancy of solutions: if $u_0\equiv a$ on $\partial\Omega$, then $J\ge 0$ on $\mathcal{C}$ and $J[a]=0$, so that the constant function $u\equiv a$ solves problem (1.8).\\

 We start with the following result:

\begin{theorem}
Let the data $\Omega, u_0, f$ satisfy (1.2)--(1.5) and assume
\begin{equation}
\mu < \begin{cases}
3, & \text{if } n = 2, \\
1 + \frac{2}{n}, & \text{if } n \geq 3.
\end{cases}
\end{equation}
Then, if (1.9) holds, problem (1.8) admits a nonconstant solution $u \in \Cclass$. If $u, v \in \Cclass$ are solutions of (1.8), then there is a constant $c$ such that $v = u + c$. Moreover, any solution is of class $C^{1,\alpha}(\Omega)$ for all $0 < \alpha < 1$.
\end{theorem}

\begin{remark}
As a matter of fact the exterior domain defined in (1.2) can be replaced by $\R^n - \overline{G}$ for a smooth bounded region $G \subset \R^n$.
\end{remark}

\begin{remark}
We have no idea whether there is a solution $u$ of problem (1.8) for which $u = u_0$ on $\partial\Omega$ holds in the classical sense. However, if the solvability of (1.1) can be shown in the space $C^2(\Omega) \cap C^0(\overline{\Omega})$, then the uniqueness results from [10] apply.
\end{remark}

\begin{remark}
With respect to condition (1.10) the case $n = 2$ seems to be of particular interest and we shortly comment on the limit exponent $\mu = 3$ occurring for nonparametric minimal surfaces:
according to Remark 1.5 below we will still find a minimizer  $u \in \Cclass$ and the constancy of solutions is excluded, however, the question of (interior) regularity of the function $u$ in general remains open. The interested reader will find some weak regularity results in Theorem 5.1.

In the specific case of nonparametric minimal surfaces, i.e. for the particular density $f_0(P) := \sqrt{1 + |P|^2}-1,$ any solution $u$ of problem (1.8) is a local minimizer of the area integral, and we may quote Theorem 14.13, p. 170, from [7] (being true in any dimension $n$) to see that $u$ is an analytic function. In consequence, adopting the reasoning from Lemma 2.3, we even obtain the uniqueness up to additive constants. As mentioned above the solution $u$ can not be a constant function, however, $u$ becomes asymptotically constant in the following sense: from Theorem 11.2, p.109, in [1] we deduce the existence of a vector $ A \in \R^2$ such that \[\lim_{|x| \to \infty} \nabla u(x) = A.\]\ But since we know that $u \in \Cclass$, we immediately deduce that $A$ must vanish.\end{remark}

\begin{remark}
If we remove condition (1.10) from Theorem 1.1 keeping the other hypotheses, then Lemma  2.1 still guarantees the existence of a BV-minimizer  $u \in \Cclass$, and the arguments presented in Section 3 (see Lemma 3.1) in addition will show that problem (1.8) does not admit constant solutions.\end{remark}

\begin{remark}
 For the particular case of radially symmetric densities, i.e. for the choice $f(P) = g(|P|)$ with an appropriate function $g,$ the situation becomes much more transparent, provided we impose the stronger bound
\[
    \mu \le 2 \quad \text{for } n = 2
\]
in condition (1.10). From Theorem~1.1 it follows that any solution $u$ of problem (1.8) is a nonconstant function of class $C^1$. Moreover, for $R > 1$, the restriction
\[
    v := u\big|_{{B}_R - \overline{B}}
\]
minimizes the functional $K$ introduced in the proof of Lemma~2.2. 

Assuming $u_0 \in C^{1,1}(\overline{B})$ replacing (1.3), we can quote the work [11] of Beck, Bul\'i\v{c}ek and Maringov\'a (see Theorem~1.1 in this reference): there is a $K$-minimizer
\[
    \overline{v} \in C^{0,1}(\overline{B}_R - B)
\]
taking the boundary data $u_0$ and $v$ on $\partial B$ and $\partial B_R$, respectively. 

Of course, we here implicitly have assumed the validity of the conditions~(1.8) from [11] for the function $g$. Moreover, we need the local Lipschitz bound for $\nabla u$, which will follow for sufficiently regular densities $g$. 

Now, referring to the uniqueness results for $K$-minimizers  stated in Theorems 4.4 and 4.32 of [9], we finally deduce:
\begin{quote}
     Under the restrictions on $u_0$, $g$ and $\mu$ stated above, the class $\mathcal{C}$ contains exactly one solution $u$ of problem (1.8). The function $u$ is nonconstant and takes the boundary values $u_0$ in the classical sense.
\end{quote}   
\end{remark}
Our paper is organized as follows: in Section 2 we collect some technical tools which will be used in Section 3 to complete the proof of Theorem 1.1. In Section 4 we present specific properties of $BV$-functions applied in Section 2. Section 5 addresses the limit case $n = 2$, $\mu = 3$ in condition (1.10) for which we establish the existence of minimizers in a Sobolev class. In the final Section 6 we briefly comment on the generalized Bernstein problem, to whose solution we are unable to contribute, and we encourage the interested reader to look at this challenging question. 

\section{Some technical preliminaries}

We start with a rather general existence result, which uses standard arguments.

\begin{lemma}
Under the assumptions (1.2)--(1.5) problem (1.8) has at least one solution $u \in \Cclass$.
\end{lemma}

\begin{proof}
Clearly $\Cclass \neq \emptyset$ holds, since $u_0$ can be extended to a function in $C_0^1(\R^n)$. Let $u_m \in \Cclass$ denote a $J$-minimizing sequence with $J$ defined in (1.8), i.e., we have as $m \to \infty$
\begin{equation}
J[u_m] \to \inf_{\Cclass} J.
\end{equation}
For $R > 1$ let $\Omega_R := B_R - \overline{B}_1$ and observe the inequality (see Section 4)
\begin{equation}
\|u_m\|_{L^1(\Omega_R)} \leq c(R) \left\{ |\nabla u_m|(\Omega_R) + \int_{\partial B_1} |\widetilde{u}_m|\,d\Hmeas^{n-1} \right\},
\end{equation}
$\widetilde{u}_m$ denoting the trace of $u_m$ on $\partial B_1$. Clearly (2.2) holds for functions $v \in C^\infty(\overline{\Omega}_R)$, hence (2.2) follows via approximation, since $u_m \in BV(\Omega_R)$. Combining (2.1) with (2.2) we get for any $R > 1$
\begin{equation}
\sup_m \left( \|u_m\|_{L^1(\Omega_R)} + |\nabla u_m|(\Omega_R) \right) \leq c(R) < \infty.
\end{equation}
Inequality (2.3) in turn implies the existence of a measurable function $u : \Omega \to \R$ such that (after passing to a subsequence without relabeling)
\begin{equation}
u \in BV(\Omega_R), \quad u_m \to u \text{ as } m \to \infty \text{ in } L^1(\Omega_R)
\end{equation}
for any $R > 1$.

We claim (compare (2.1))
\begin{equation}
u \in \Cclass \quad \text{and} \quad J[u] = \inf_{\Cclass} J,
\end{equation}
which will prove Lemma 2.1.

\emph{ad (2.5):} According to Section 4 we can assume that for the functions $u_m$ it holds for almost all $R > 1$ (``good radii'') and for any $m \in \N$
\begin{equation}
|\nabla u|(\partial B_R) = |\nabla u_m|(\partial B_R) = 0,
\end{equation}
moreover, after passing to a subsequence, we may additionally assume that for almost all $R>1$ we have
\begin{equation}
\lim_{m \to \infty} \int_{\partial B_R} |u_m - u| \, d\mathcal{H}^{n-1} = 0.
\end{equation}
 Note that according to (2.6) the interior and exterior traces on $\partial B_R$ coincide. We fix a good radius $R$ and extend $v \in BV(\Omega_R)$ to a function $\widehat{v} \in BV(B_{2R})$ by letting
\[
\widehat{v} := \begin{cases}
v & \text{on } \Omega_R, \\
u_0 & \text{on } B_1, \\
u & \text{on } B_{2R} - \overline{B}_R,
\end{cases}
\]
moreover, we define
\[
\widehat{I}[w] := \int_{B_{2R}} f(\nabla w), \quad w \in BV(B_{2R}).
\]
Noting that according to (2.4)
\[
\widehat{u}_m \to \widehat{u} \text{ in } L^1(B_{2R}) \text{ as } m \to \infty,
\]
we find
\begin{equation}
\widehat{I}[\widehat{u}] \leq \liminf_{m \to \infty} \widehat{I}[\widehat{u}_m].
\end{equation}
By definition we have (using (2.6))
\begin{align*}
\widehat{I}[\widehat{u}] &= \int_{B_1} f(\nabla u_0)\,dx + \int_{\partial B_1} f(\nabla \widehat{u}) \\
&\quad + \int_{\Omega_R} f(\nabla u) + \int_{\partial B_R} f(\nabla \widehat{u}) + \int_{B_{2R} - \overline{B}_R} f(\nabla u) \\
&= \int_{\Omega_R} f(\nabla u) + \int_{\partial B_1} f_\infty((u_0 - u)\mathcal{N})\,d\Hmeas^{n-1} \\
&\quad + \int_{B_1} f(\nabla u_0)\,dx + \int_{B_{2R} - \overline{B}_R} f(\nabla u)
\end{align*}
and ($\nu$ denoting the exterior normal field)
\begin{align*}
\widehat{I}[\widehat{u}_m] &= \int_{\Omega_R} f(\nabla u_m) + \int_{\partial B_1} f_\infty((u_0 - u_m)\mathcal{N})\,d\Hmeas^{n-1} \\
&\quad + \int_{B_1} f(\nabla u_0)\,dx + \int_{B_{2R} - \overline{B}_R} f(\nabla u)+ \int_{\partial B_R} f_\infty \bigl( (u - u_m) \nu \bigr) \, d\mathcal{H}^{n-1},
\end{align*}
thus, using the limit behaviour described in (2.7), inequality (2.8) turns into
\begin{align*}
&\int_{\Omega_R} f(\nabla u) + \int_{\partial B_1} f_\infty((u_0 - u)\mathcal{N})\,d\Hmeas^{n-1} \\
&\qquad \leq \liminf_{m \to \infty} \left( \int_{\Omega_R} f(\nabla u_m) + \int_{\partial B_1} f_\infty((u_0 - u_m)\mathcal{N})\,d\Hmeas^{n-1} \right).
\end{align*}
The right-hand side is bounded from above by $\liminf_{m \to \infty} J[u_m]$ with $J$ defined in (1.8), hence we arrive at (2.5) by passing to the limit $R \to \infty$. This completes the proof of Lemma 2.1.
\end{proof}

\begin{lemma}
In addition to the hypotheses of Lemma 2.1 we assume that (1.10) holds for the ellipticity exponent $\mu$. Then any solution of the variational problem (1.8) is of class $C^{1,\alpha}(\Omega)$ for $0 < \alpha < 1$.
\end{lemma}

\begin{proof}
Let $u$ denote a solution of (1.8) and choose a radius $R > 1$ such that $|\nabla u|(\partial B_R) = 0$, which means that the traces $u_{\partial B_R}^{\pm}$ have a common value $u_R$. One easily shows that $\widetilde{u} := u|_{B_R - \overline{B}_1}$ is a minimizer of the functional
\begin{align*}
K[w] &:= \int_{B_R - \overline{B}_1} f(\nabla w) \\
&\quad + \int_{\partial B_1} f_\infty((u_0 - w)\mathcal{N})\,d\Hmeas^{n-1} + \int_{\partial B_R} f_\infty((u_R - w)\nu)\,d\Hmeas^{n-1}
\end{align*}
in the space $BV(B_R - \overline{B}_1)$, which means that we are in the situation described in Appendix A.1 of [9], hence we can quote Theorem 4.4, p.~100, and Theorem 4.32, p.~123, from this reference to deduce $\widetilde{u} \in C^{1,\alpha}(B_R - \overline{B}_1)$. Since $R$ can be taken arbitrarily large, the proof is complete.
\end{proof}

\begin{lemma}
If $u$ and $v$ are solutions of (1.8) under the hypotheses of Lemma 2.2, then it holds $v = u + c$ for some $c \in \R$.
\end{lemma}

\begin{proof}
According to Lemma 2.2 we have $\nabla^s u = \nabla^s v = 0$. The strict convexity of $f$ then implies $\nabla u = \nabla v$, since otherwise we would have $J[\frac{1}{2}u + \frac{1}{2}v] < \frac{1}{2}J[u] + \frac{1}{2}J[v] = \inf_{\Cclass} J$ leading to a contradiction.
\end{proof}

\section{Proof of Theorem 1.1}

Let the assumptions of  Theorem 1.1 hold and note that according to Lemmas 2.1--2.3 it remains to show that condition (1.9) rules out the constancy of a solution $u \in \Cclass$ to problem (1.8). This important observation does not use assumption (1.10) and we therefore give a separate formulation in\begin{lemma}[Non-constancy of minimizers under (1.9)]
Assume that $\Omega$, $u_0$, $f$ satisfy (1.2)--(1.5) and (1.9). Then problem (1.8)
does not admit any constant solution $u\equiv c$ $(c\in\mathbb{R})$.
\end{lemma}

\begin{proof}
From $f(0)=0$, $\nabla f(0)=0$ and the strict convexity of $f$ we get $f(P)>0$ for
$P\neq 0$. Since $t\mapsto f(tP)/t$ is increasing on $(0,\infty)$, it follows that
\begin{equation*}
f_\infty(P)\geq f(P)>0 \quad\text{for all } P\neq 0. \tag{$\ast$}
\end{equation*}
Suppose by contradiction that $u\equiv c$ minimizes $J$ in $\mathcal{C}$. By (1.3)
we may choose $\varphi\in C^1_0(\mathbb{R}^n)$ such that $\varphi=u_0-c$ on
$\overline{B}$. For $0<\varepsilon<1$ we have $c+\varepsilon\varphi\in\mathcal{C}$
and $u_0-(c+\varepsilon\varphi)=(1-\varepsilon)(u_0-c)$ on $\partial B$. The homogeneity of $f_\infty$ and $f(0)=0$ imply
\[
J[c+\varepsilon\varphi]-J[c]
=\int_\Omega f(\varepsilon\nabla\varphi)\,\mathrm{d}x-\varepsilon J[c].
\]
By (1.4) and (1.5),
\[
f(P)=\int_0^1(1-t)\,D^2f(tP)(P,P)\,\mathrm{d}t\leq\frac{\Lambda}{2}|P|^2,
\]
hence
\[
J[c+\varepsilon\varphi]-J[c]
\leq\varepsilon^2\,\frac{\Lambda}{2}\int_\Omega|\nabla\varphi|^2\,\mathrm{d}x
-\varepsilon J[c].
\]
Finally, (1.9) and $(\ast)$ give
\[
J[c]=\int_{\partial B}f_\infty\big((u_0-c)\mathcal{N}\big)\,\mathrm{d}\Hn>0.
\]
Therefore $J[c+\varepsilon\varphi]<J[c]$ for $\varepsilon>0$ sufficiently small,
a contradiction.
\end{proof}
By Lemmas 2.1–2.3 and Lemma 3.1, the proof of Theorem 1.1 is complete.
\section{Some properties of $BV$-functions}

We here like to discuss the properties (2.2) and (2.6), (2.7) of the sequence $u_m$ (or a properly chosen subsequence), which has been introduced at the beginning of the proof of Lemma 2.1. For proving (2.2) we let $v \in BV(\Omega_R)$ for some $R > 1$ and observe that according to Remark~3.22, p.~132, in [8] the function $v$ can be approximated by a sequence $v_k \in C^\infty(\overline{\Omega}_R)$ in the strict sense (compare Definition~3.14, p.~124, in [8]). Quoting the continuity of the trace operator with respect to this convergence (see Theorem~3.88, p.~181, in [8]) we see that it suffices to prove (2.2) for $v \in C^\infty(\overline{\Omega}_R)$. However, this is an easy exercise.
In conclusion, we arrive at the local uniform bound (2.3) for the sequence $u_m$, and we may therefore pass to (2.4). 

Finally it remains to prove the validity of (2.6) and (2.7): according to Remark~2.13, p.~38, in [7], the sets
\begin{align*}
N(u) &:= \{ R > 1 : |\nabla u|(\partial B_R) > 0 \}, \\
N(u_m) &:= \{ R > 1 : |\nabla u_m|(\partial B_R) > 0 \}, \quad m \in \N
\end{align*}
have measure zero, hence (2.6) holds for any $R > 1$ with an exceptional set $\mathcal{N}:= N(u) \cup \bigcup_{m=1}^\infty N(u_m)$ of measure zero.

To verify (2.7), fix any \(k \in \mathbb{N}\), \(k \geq 2\). By (2.4) and Fubini's theorem (using polar coordinates on \(\Omega_k = B_k - \overline{B}_1\)), we have\\\\
\(\lim _{m\rightarrow \infty }\int _{1}^{k}\left(\int _{\partial B_{R}}|{}u_{m}-u|{}\,d\mathcal{H}^{n-1}\right)dR=\lim _{m\rightarrow \infty }\int _{\Omega _{k}}|{}u_{m}-u|{}\,dx=0.\)\\\\
Note that for \(R \in (1, k) - \mathcal{N}\), the inner and outer traces of \(u_{m}\) and \(u\) on \(\partial B_R\) coincide and agree with the \(\mathcal{H}^{n-1}\)-a.e. values of the respective \(L^{1}\)-representatives on \(\partial B_R\) (see, e.g., Theorem 3.77, p. 171, in [8]). Passing to a subsequence, we therefore find
\(\lim _{m\rightarrow \infty }\int _{\partial B_{R}}|{}u_{m}-u|{}\,d\mathcal{H}^{n-1}=0\)
for almost all \(R \in (1, k)\). Applying a standard diagonalization argument with respect to \(k \in \mathbb{N}\), we obtain a subsequence (still denoted by \(u_{m}\)) such that (2.7) holds for almost all \(R > 1.\)
\qed\section{Remarks on the limit case $n = 2$, $\mu = 3$}
We return to the first part of Remark 1.4 examining the question of regularity for the limit case
\begin{equation}
n = 2, \quad \mu = 3
\end{equation}
in more detail. To be precise, we refer to the notation introduced in Theorem 1.1 and assume that all the hypotheses are satisfied with the exception that now condition (1.10) is replaced by (5.1). Let us consider the set (compare (1.7))
\[
\mathcal{M} := \{ u \in \mathcal{C} : u \text{ is a solution of (1.8)} \}
\]
and recall (see Remark 1.5) that $\mathcal{M} \neq \emptyset$; in addition, $\mathcal{M}$ does not contain any constant function. 

We have no hope for interior $C^1$-regularity of minimizers in the setting of (5.1), however, we can show

\begin{theorem}
Under the above assumptions on the data, i.e.\ in the situation of Theorem 1.1 now with (5.1) instead of (1.10), we find a minimizer $w \in \mathcal{M}$ such that
\begin{equation}
w \in W^{1,1}_{\mathrm{loc}}(\Omega).
\end{equation}
Moreover, if $w_1, w_2 \in \mathcal{M}$ have the property (5.2), then there is a constant $c$ such that $w_2 = w_1 + c$.
\end{theorem}

\begin{proof}
For the last claim we can argue as in the proof of Lemma 2.3, since clearly $\nabla^s w_1 = \nabla^s w_2 = 0$.
We fix an arbitrary minimizer $u \in \mathcal{M}$ and choose a sequence of radii $r_k > 1$ such that
\begin{equation} 
   |\nabla u|(\partial B_{r_k}) = 0, \quad r_k < r_{k+1}, \quad \lim_{k \to \infty} r_k = \infty.
\end{equation}
According to the first statement in (5.3) the function $u$ has a well-defined trace $u_k \in L^1(\partial B_{r_k})$ on $\partial B_{r_k}$, and on the class $BV(\Omega_{r_k})$, $\Omega_{r_k} := B_{r_k} - \overline{B}$, we define the functional
\begin{align*}
    K_k[v] &:= \int_{\Omega_{r_k}} f(\nabla v) + \int_{\partial B} f_\infty((u_0 - v)\mathcal{N}) \, d\mathcal{H}^1 \\
    &\quad + \int_{\partial B_{r_k}} f_\infty((u_k - v)\mathcal{N}) \, d\mathcal{H}^1.
\end{align*}
(Note: the sum of the two boundary integrals is just equal to
\[
    \int_{\partial \Omega_{r_k}} f_\infty((\widetilde{u}_k - v)\mathcal{N}) \, d\mathcal{H}^1,
\]
where $\widetilde{u}_k \in W^{1,1}(\Omega_{r_k})$ has been chosen  such that $\widetilde{u}_k = u_0$ on $\partial B$, $\widetilde{u}_k = u_k$ on $\partial B_{r_k}$; we refer for instance to [7], 2.16 Theorem, p.~41.)

Quoting Theorem 4.31, p.~123, from [9] we find a function $w_k \in W^{1,1}(\Omega_{r_k})$ with the property
\begin{equation} 
    K_k[w_k] \leq K_k[v] \quad \text{for all } v \in BV(\Omega_{r_k}).
\end{equation}
From (5.4) we get (recall (5.3))
\[
K_k[w_k] \leq K_k\big[u|_{\Omega_{r_k}}\big] \leq J[u],
\]
and by dropping the boundary term over $\partial B_{r_k}$ on the left-hand side, we deduce for any $k \in \mathbb{N}$
\begin{equation}
\int_{\Omega_{r_k}} f(\nabla w_k) + \int_{\partial B} f_\infty\big((u_0 - w_k)\nu\big) \, d\mathcal{H}^1 \leq J[u].
\end{equation}
Clearly the bound (5.5) yields inequality (2.3) with the help of estimate (2.2), now applied on the domains $\Omega_{r_k}$ and to the functions $w_k$. If we fix $m$, then we obtain for all $k \geq m$
\begin{equation}
\int_{\Omega_{r_m}} |\nabla w_k| + \int_{\Omega_{r_m}} |w_k| \, dx \leq L(m)
\end{equation}
for a finite number $L(m)$ independent of $k$, thus after passing to a subsequence, we find a function $w \in \mathcal{C}$ such that $w_k \to w$ in $L^1_{\mathrm{loc}}(\Omega)$, more precisely, in $L^1(\Omega_R)$ for any $R > 1$, which minimizes the functional $J$:

In order to prove $w \in \mathcal{C}$ together with the $J$-minimizing property of $w$ we observe (compare (2.7)) that
\begin{equation}
    \lim_{k \to \infty} \int_{\partial B_R} |w - w_k| \, d\mathcal{H}^1 = 0
\end{equation}
holds for almost all $R > 1$, where of course we assume $|\nabla w|(\partial B_R) = 0$, which gives a well-defined trace of $w$ on $\partial B_R$.  We proceed similarly as after (2.7): fix $R > 1$ with (5.7) and consider $k \in \mathbb{N}$ such that $r_k > R$. For functions $v \in BV(\Omega_R)$ we define $\widehat{v} \in BV(B_{2R})$ as
\[
    \widehat{v} := \begin{cases}
        u_0 & \text{on } B, \\
        v & \text{on } \Omega_R, \\
        w & \text{on } B_{2R} - \overline{B_R}
    \end{cases}
\]
and introduce on $BV(B_{2R})$ the functional
\[
    \widehat{K}[v] := \int_{B_{2R}} f(\nabla v).
\]
From $\widehat{w}_k \to \widehat{w}$ in $L^1(B_{2R})$ it follows (see (2.8))
\[
    \widehat{K}[\widehat{w}] \leq \liminf_{k \to \infty} \widehat{K}[\widehat{w}_k],
\]
which by (5.7) implies
\begin{equation} 
    \begin{aligned}
        \int_{\Omega_R} f(\nabla w) &+ \int_{\partial B} f_\infty((u_0 - w)\nu) \, d\mathcal{H}^1 \leq \\
        &\liminf_{k \to \infty} \left( \int_{\Omega_R} f(\nabla w_k) + \int_{\partial B} f_\infty((u_0 - w_k)\nu) \, d\mathcal{H}^1 \right).
    \end{aligned}
\end{equation}
Recalling estimate (5.5), we deduce from inequality (5.8) the bound
\[
    \int_{\Omega_R} f(\nabla w) + \int_{\partial B} f_\infty\big((u_0 - w)\nu\big) \, d\mathcal{H}^1 \leq J[u],
\]
which clearly implies $w \in \mathcal{C}$ (by letting $R \to \infty$ for a suitable sequence of radii) together with $J[w] \leq J[u]$; since $u$ is a $J$-minimizer, the $J$-minimality of $w$ follows. Finally, we combine (5.6) with part ii) of Theorem 4.31, p.~123, from [9] to get claim (5.2). 

To make the conclusion (5.2) via Theorem~4.31 in [9] more precise, fix $m \in \mathbb{N}$ and consider the annulus $\Omega_{r_m} := B_{r_m} - \overline{B}$. By the uniform  bound (5.6) and part ii) of Theorem 4.31, there exist constants $c_1(m), c_2(m) < \infty$ independent of $k$ such that for all $k \geq m$,
\begin{equation}
    \|w_k\|_{L^1(\Omega_{r_m})} \leq c_1(m)
    \quad \text{and} \quad
    \int_{\Omega_{r_m}} |\nabla w_k| \ln(1 + |\nabla w_k|) \, dx \leq c_2(m),
\end{equation}
where for notational simplicity we assumed that in the integral for the logarithmic energy we can take the whole ring with outer radius $r_m$ and inner radius 1. Actually the inner radius has to be chosen as $1+\epsilon$ for some arbitrarily small positive number $\epsilon.$

For a detailed exposition leading to the construction of the particular minimizers $w_k,$ we refer to the approximation procedure outlined in Theorem 4 from [12] noting that the constant $c$ appearing in this theorem just depends on the geometry, the $W^{1,1}$-norm of the boundary data and on $f$, hence, in our situation, the constant is of the form $c_2(m).$  Then, adapting the same arguments as outlined below to the sequence $(u_\delta)$ from Theorem 4 in [12] , we arrive at the function $w_k$ as the limit of the approximating sequence $(u_\delta)$ together with estimate (5.9).

The limit procedure already used in [12] and now being applied to the sequence $(w_k)$ follows standard lines: since the function $\Phi \colon [0, \infty) \to [0, \infty)$ defined by $\Phi(t) := t \ln(1 + t)$ is continuous, convex, and satisfies
\begin{equation*}
    \lim_{t \to \infty} \frac{\Phi(t)}{t} = \infty,
\end{equation*}
the de la Vall\'ee-Poussin Theorem implies that the sequence of gradients $(\nabla w_k)_{k \geq m}$ is bounded and equi-integrable in $L^1(\Omega_{r_m}; \mathbb{R}^2)$. By the Dunford--Pettis Theorem, $(\nabla w_k)_{k \geq m}$ is relatively weakly compact in $L^1(\Omega_{r_m}; \mathbb{R}^2)$. Passing to a further subsequence if necessary, there exists $g \in L^1(\Omega_{r_m}; \mathbb{R}^2)$ such that
\begin{equation*}
    \nabla w_k \rightharpoonup g \quad \text{weakly in } L^1(\Omega_{r_m}; \mathbb{R}^2) \text{ as } k \to \infty.
\end{equation*}
Since $w_k \to w$ strongly in $L^1(\Omega_{r_m})$, passing to the limit in the definition of weak derivatives yields
\begin{equation*}
    \int_{\Omega_{r_m}} w \, \partial_i \varphi \, dx
    = \lim_{k \to \infty} \int_{\Omega_{r_m}} w_k \, \partial_i \varphi \, dx
    = -\lim_{k \to \infty} \int_{\Omega_{r_m}} \partial_i w_k \, \varphi \, dx
    = -\int_{\Omega_{r_m}} g_i \, \varphi \, dx
\end{equation*}
for all $\varphi \in C_c^\infty(\Omega_{r_m})$ and $i \in \{1, 2\}$. Hence $w$ possesses the weak gradient $\nabla w = g \in L^1(\Omega_{r_m}; \mathbb{R}^2)$, which gives $w \in W^{1,1}(\Omega_{r_m})$. 

Moreover, since the convex integrand $\xi \mapsto \Phi(|\xi|)$ induces a strongly (and thus, by Mazur's Theorem, weakly) lower semicontinuous functional on $L^1(\Omega_{r_m}; \mathbb{R}^2)$, we also get the bound for the logarithmic integral  of $\nabla w$  in the limit, more precisely it holds
\begin{equation*}
    \int_{\Omega_{r_m}} |\nabla w| \ln(1 + |\nabla w|) \, dx
    \leq \liminf_{k \to \infty} \int_{\Omega_{r_m}} |\nabla w_k| \ln(1 + |\nabla w_k|) \, dx
    \leq c_2(m).
\end{equation*}
Finally, since $m \in \mathbb{N}$ was arbitrary and $\bigcup_{m \in \mathbb{N}} \Omega_{r_m} = \Omega := \mathbb{R}^2 - \overline{B}$, we conclude that $w \in W^{1,1}_{\mathrm{loc}}(\Omega)$ together with the local logarithmic integrability of $\nabla w. $ 
\end{proof}

\section{Closing remarks: scope of our results and Bernstein's theorem}

Bernstein's theorem in its classical form states (see [13], [14]) that any solution $v \in C^2(\mathbb{R}^2)$ of the nonparametric minimal surface equation
\begin{equation}\label{eq:6.1}
  \operatorname{div}\bigl(\nabla f_0(\nabla v)\bigr) = 0 \quad \text{on } \mathbb{R}^2
\end{equation}
must be an affine function. We are interested in the following question:

\medskip
\begin{quote}
    \noindent\textbf{The Generalized Bernstein problem:} Let $n = 2$ and replace $f_0$ in equation \eqref{eq:6.1} by a density $f$ with the properties (1.4) and (1.5) together with $\mu < 3$. Do there exist entire solutions $v \in C^2(\mathbb{R}^2)$ of
\begin{equation}\label{eq:6.2}
  \operatorname{div}\bigl(\nabla f(\nabla v)\bigr) = 0 \quad \text{on } \mathbb{R}^2
\end{equation}
being non-affine?\end{quote}
The following idea for the construction of non-affine entire solutions turns out to be wrong, showing that our previous results do not contribute to a solution of the generalized Bernstein problem:

\medskip
\noindent\textit{There might exist boundary data $u_0$ satisfying (1.3) and (1.9) and radii $R>1$ such that the restriction $u|_{\R^2\setminus B_R}$ of the solution $u$ from Theorem~1.1 (unique up to constants) can be extended smoothly across $\partial B_R$ to an entire solution $v$ of equation \eqref{eq:6.2}.}

\medskip
Note that $v$ can be neither constant ($u$ solves (1.8), and Remark~1.5 rules out $u=\text{const}$) nor affine (affine functions with $\nabla u\neq 0$ do not belong to $\Cclass$). In other words: one would have a genuine counterexample to the validity of Bernstein's theorem in this more general setting.

\bigskip
\noindent\textbf{Disproof:} Suppose $v$ can be generated as a solution of \eqref{eq:6.2} as described above. For $i=1,2$ we immediately have on account of \eqref{eq:6.2}
\begin{equation}
\int_{\R^2} D^2 f(\nabla v)\,(\nabla\partial_i v,\nabla\varphi)\,dx = 0 \label{eq:6.3}
\end{equation}
for all $\varphi$ with compact support. Let $r>R$ and $\eta\in C_0^1(B_{2r})$ with $0\le\eta\le 1$, $\eta\equiv 1$ on $B_r$ and $|\nabla\eta|\le c/r$. Choosing $\varphi=\eta^2\partial_i v$ in \eqref{eq:6.3} and using the Cauchy--Schwarz inequality, we obtain
\begin{align}
&\int_{B_{2r}} D^2 f(\nabla v)(\nabla\partial_i v,\nabla\partial_i v)\,\eta^2\,dx \notag\\
&\quad\le 2\left(\int_{B_{2r}\setminus B_r}D^2 f(\nabla v)(\nabla\partial_i v,\nabla\partial_i v)\,\eta^2\,dx\right)^{1/2} \notag\\
&\qquad\quad\cdot\left(\int_{B_{2r}\setminus B_r}D^2 f(\nabla v)(\nabla\eta,\nabla\eta)\,|\partial_i v|^2\,dx\right)^{1/2}. \label{eq:6.4}
\end{align}
For the second integral on the right-hand side of \eqref{eq:6.4}, assumption (1.5) yields the upper bound (note that $u=v$ outside $B_R$)
\[
c\,r^{-2}\int_{B_{2r}\setminus B_r}|\partial_i u|^2\,\frac{1}{1+|\nabla u|}\,dx,
\]
and because $u\in\Cclass$, this is bounded independently of $r$. Together with Young's inequality, \eqref{eq:6.4} (recall that $r>R$ is arbitrary) therefore gives
\[
\int_{\R^2}D^2 f(\nabla v)(\nabla\partial_i v,\nabla\partial_i v)\,dx<\infty,
\]
so that, returning to \eqref{eq:6.4}, we finally obtain (letting $r\to\infty$)
\[
\int_{\R^2}D^2 f(\nabla v)(\nabla\partial_i v,\nabla\partial_i v)\,dx=0.
\]
One easily shows that  this equation implies $\nabla^2 v=0$ and we therefore arrive at a contradiction. 

\qed

\medskip
We close by remarking that to our knowledge a satisfying answer to the generalized Bernstein problem is still missing. However, our calculations show that apart from the constant functions no entire solution $v$ of equation \eqref{eq:6.2} exists such that the energy term $\int\limits_{\mathbb{R}^2} f(\nabla v) \, dx$ is finite.

\section*{References}\begin{enumerate}\item[{1}] R. Osserman, \textit{A survey of minimal surfaces}. Second Edition, Dover Publications, New York 1986.\item[{2}] E. Kuwert, \textit{A bound for minimal graphs with a normal at infinity}. Calc. Var. Partial Differential Equations 1 no.4 (1993), 407--416.\item[{3}] N. Kutev, F. Tomi, \textit{Existence and nonexistence for the exterior Dirichlet problem for the minimal surface equation in the plane}. Differential Integral Equations 11 no.6 (1998), 917--928.\item[{4}] N. do Espírito-Santo, J. Ripoll, \textit{Some existence results on the exterior Dirichlet problem for the minimal hypersurface equation}. Ann. Inst. H. Poincaré C Anal. Non Linéaire 28 no. 3 (2011), 385--393.\item[{5}] J. Ripoll, F. Tomi, \textit{On solutions to the exterior Dirichlet problem for the minimal surface equation with catenoidal ends}. Adv. Calc. Var. 7 no. 2 (2014), 205--226.\item[{6}] A. Aiolfi, C. Assmann, J. Ripoll, \textit{The Dirichlet problem for the minimal surface equation on unbounded helicoidal domains of $\mathbb{R}^3$}. arXiv 2023.\item[{7}] E. Giusti, \textit{ Minimal surfaces and functions of bounded variation}. Birkhäuser, Basel 1984.\item[{8}] L. Ambrosio, N. Fusco, D. Pallara, \textit{ Functions of bounded variation and free discontinuity problems}. Oxford University Press, New York 2000.\item[{9}] M. Bildhauer, \textit{Convex variational problems. Linear, nearly linear and anisotropic growth conditions}. Lecture Notes in Mathematics, vol. 1818, Springer-Verlag, Berlin 2003. \item[{10}] M. Bildhauer, M. Fuchs, \textit{Uniqueness results for the exterior Dirichlet and Neumann problem in two dimensions for the Euler-Lagrange equations of variational integrals with linear growth}. arXiv 2026. \item[{11}] L. Beck, M. Bul\'i\v{c}ek, E. Maringov\'a, \textit{Globally Lipschitz minimizers for variational problems with linear growth.} {ESAIM Control Optim. Calc. Var.} 24 (2018), no. 4, 1395-1413. \item[{12}] M. Bildhauer, \textit{Two dimensional variational problems with linear growth.} {manuscripta math.} 110 (2003), 325-342.\item[{13}] S. Bernstein, \textit{Sur un théorème de géométrie et ses applications aux équations aux dérivées partielles du type elliptique.} Comm. de la Soc. Math. de Kharkov (2ème sér.) 15 (1915--1917), 38--45.\item[{14}] S. Bernstein, \textit{Über ein geometrisches Theorem und seine Anwendungen auf die partiellen Differentialgleichungen vom elliptischen Typus.} Math. Z. 26 (1927), 551--558.\end{enumerate}\
\
\begin{minipage}[t]{0.48\textwidth}

\textbf{Michael Bildhauer}\\
Saarland University\\
Department of Mathematics\\
P.O. Box 15 11 50\\
66041 Saarbrücken, Germany\\
\texttt{bibi@math.uni-sb.de}

\end{minipage}
\hfill
\begin{minipage}[t]{0.48\textwidth}

\textbf{Martin Fuchs}\\
Saarland University\\
Department of Mathematics\\
P.O. Box 15 11 50\\
66041 Saarbrücken, Germany\\
\texttt{fuchs@math.uni-sb.de}

\end{minipage}
\end{document}